\documentclass[a4paper,11pt]{article}

\usepackage[small,bf,hang]{caption} 

\usepackage[ruled,linesnumbered]{algorithm2e}
\usepackage{amsmath,amsthm,amssymb}
\usepackage{graphicx,subcaption,tikz}
\usepackage{comment,xspace,paralist}							
\usepackage[shortlabels]{enumitem}
\setlist[itemize]{itemsep=2pt,parsep=0pt,topsep=4pt,partopsep=0pt}
\setlist[enumerate]{label=\upshape(\alph*),itemsep=2pt,parsep=0pt,topsep=4pt,partopsep=0pt}	
\usepackage{hyperref}
\usepackage{changepage}
\hypersetup{
    colorlinks=true,
    citecolor = blue,
    linkcolor=blue,
    filecolor=magenta,
    urlcolor=cyan,
}
\usepackage[margin=1in]{geometry}
\usepackage{verbatim}
\usepackage[capitalize]{cleveref}
\usepackage{color}
\usepackage{authblk}

\usetikzlibrary{decorations.pathreplacing, calligraphy}

\definecolor{ptInk}{HTML}{1D2A36}
\definecolor{ptTeal}{HTML}{14665F}
\definecolor{ptSlate}{HTML}{385B80}
\definecolor{ptRust}{HTML}{88451F}
\tikzset{
    pt diagram/.style={
        x=.07\linewidth, y=1cm, font=\small, text=ptInk,
        line cap=round, line join=round, inner sep=1.2pt
    },
    pt set/.style={draw=ptTeal, fill=ptTeal!5, line width=.62pt},
    pt dashed/.style={draw=ptSlate, dash pattern=on 3pt off 2pt, line width=.7pt},
    pt inner/.style={draw=ptTeal, fill=ptTeal!12, line width=.55pt},
    pt edge/.style={draw=ptInk, line width=.85pt},
    pt vertex/.style={circle, fill=ptInk, inner sep=0pt, minimum size=4.6pt},
    pt top/.style={draw=ptRust, line width=.58pt, rounded corners=1.8pt},
    pt bottom/.style={draw=ptSlate, line width=.58pt, rounded corners=1.8pt},
    pt block/.style={draw=ptInk, line width=.55pt, rounded corners=2.2pt}
}

\newtheorem{theorem}{Theorem}[section]
\newtheorem{lemma}[theorem]{Lemma}

\Crefname{claim}{Claim}{Claims}

\Crefname{subsection}{Subsection}{Subsections}

\Crefname{conjecture}{Conjecture}{Conjectures}
\theoremstyle{definition}

\newtheorem{observation}{Observation}

\expandafter\let\expandafter\oldproof\csname\string\proof\endcsname
\let\oldendproof\endproof
\renewenvironment{proof}[1][\proofname]{%
	\oldproof[\normalfont\bfseries #1]%
}{\oldendproof}

\newcommand{\Pk}[1]{(\mathcal{P}_{#1})}

\newcommand{\arxiv}[1]{\href{https://arxiv.org/abs/#1}{\texttt{arXiv:#1}}}

\usepackage{libertinus}

    \title{A quasi-polynomial chromatic bound for graphs with no long induced path}

    \author[1]{Yidong Zhou}
    
    \author[2]{Shenwei Huang}

    \author[3]{Yuwen Zhou}

    \affil[1] {College of Computer Science, Nankai University, Tianjin 300350, China.}
    
	\affil[2] {School of Mathematical Sciences and LPMC, Nankai University, Tianjin 300071, P.R.~China. Email: {\tt shenweihuang@nankai.edu.cn}.}

    \affil[3] {Irving K. Barber Faculty of Science, University of British Columbia Okanagan, Kelowna, BC V1V 1V7, Canada.}

\begin{document}

\maketitle

\begin{abstract}
    For each integer $t\ge 3$, we prove that every nonempty graph $G$ with no induced path on $t$ vertices satisfies $\chi(G)\le w^{c_t\log_2 w}$, where $w=\omega(G)$ and $c_t$ depends only on $t$.
    This extends the quasi-polynomial bounds for $P_5$-free and $P_6$-free graphs to every fixed path.

\medskip

\end{abstract}

\section{Introduction}

    All graphs are finite and simple.
    We write $\chi(G)$ and $\omega(G)$ for the chromatic number and the clique number of a graph $G$, respectively.
    Let $P_t$ denote the path on $t$ vertices.
    A graph is $P_t$-free if it has no induced subgraph isomorphic to $P_t$.
    All logarithms have base two unless another base is indicated.

    For a fixed integer $t\ge 2$, how large can the chromatic number of a $P_t$-free graph be in terms of its clique number?
    Gy\'arf\'as~\cite[Theorem~2.4 and Problem~2.6]{Gyarfas} proved that every nonempty $P_t$-free graph $G$ satisfies $\chi(G)\le (t-1)^{\omega(G)-1}$ and asked for improved bounds.
    Gravier, Ho\`ang and Maffray~\cite[Corollaries~1.2 and~1.4]{GHM} lowered the base of the exponential to $t-2$ for $t\ge 4$.
    More recently, Oum~\cite[Theorem~1]{Oum} proved that $\chi(G)\le 3(t-3)^{\omega(G)+4}$ for $t\ge 5$.

    Esperet, Lemoine, Maffray and Morel~\cite[Section~1]{ELMM} asked whether, for each fixed $t$, the chromatic number of a $P_t$-free graph is bounded by a polynomial in its clique number.
    For $P_5$-free graphs with $\omega(G)\ge 3$, Scott, Seymour and Spirkl~\cite[Theorem~1.5]{SSS} proved that $\chi(G)\le \omega(G)^{\log\omega(G)}$.
    Nguyen~\cite[Theorem~1.3]{Nguyen} subsequently proved a polynomial bound for $P_5$-free graphs.
    For nonempty $P_6$-free graphs, Huang, Zhou and Zhou~\cite[Theorem~1.1]{HZZ} obtained the bound $\chi(G)\le \omega(G)^{c\log\omega(G)}$ with $c=45/\log(4/3)$.
    We prove a bound of the same form for every fixed $t$.

    \begin{theorem}\label{thm:main}
        For every integer $t\ge 3$ there is a constant $c_t>0$ such that every nonempty $P_t$-free graph $G$ with $w=\omega(G)$ satisfies $\chi(G)\le w^{c_t\log w}$.
    \end{theorem}

    Theorem~\ref{thm:main} improves the exponential dependence on $w$ for every fixed $t\ge 7$.
    The bound is quasi-polynomial, and the question of Esperet et al.\ remains open for $t\ge 6$.


    For the induction we need a partition result that also applies to graphs containing induced paths on $t$ vertices.
    A \emph{labeling} of $G$ is a map $\ell:V(G)\to\mathbb Z$.
    The vertices of any one label form a \emph{label class}, which need not be stable.
    For $k\ge 2$, we say that $(G,\ell)$ satisfies $\Pk{k}$ if there is no induced path $x_1$-$\cdots$-$x_k$ such that $\ell(x_1)<\ell(x_i)$ for all $2\le i\le k$.
    Either end may be chosen as $x_1$.
    In particular, the condition is inherited by induced subgraphs with the restricted labeling.
    For $X\subseteq V(G)$ we write $\omega(X)=\omega(G[X])$, with $\omega(\emptyset)=0$.

    \begin{theorem}\label{thm:ordered}
        For every integer $k\ge 2$ there exist a constant $b_k\ge 1$ and a nonzero polynomial $p_k$ with nonnegative integer coefficients such that the following holds.
        Let $w\ge 2$ be an integer, let $0<d<w$ be real, and let $G$ be a graph with $\omega(G)\le w$.
        Suppose that $(G,\ell)$ satisfies $\Pk{k}$ and every label class has clique number at most $w-d$.
        Then $V(G)$ can be partitioned into at most $p_k(w)$ sets, each of clique number at most $w-d/b_k$.
    \end{theorem}



    We now prove Theorem \ref{thm:main} assuming Theorem~\ref{thm:ordered}.

    \begin{proof}[Proof of Theorem~\ref{thm:main}]
        Give the vertices of $G$ distinct labels. 
        Since $G$ is $P_t$-free, the resulting labeling satisfies $\Pk{t}$.
        Put $\rho=1-1/(2b_t)$, where $b_t$ is given by Theorem \ref{thm:ordered}.
        For $X\subseteq V(G)$ with $u=\omega(X)\ge 2$, the restricted labeling satisfies $\Pk{t}$ and each label class has clique number at most $1\le u/2$.
        Theorem~\ref{thm:ordered} applied to $G[X]$ with parameters $u,u/2$ partitions $X$ into at most $p_t(u)$ sets of clique number at most $\rho u$.

        Starting with $V(G)$, repeat this operation on every part of clique number at least two, using its own clique number as $u$.
        Each part produces at most $p_t(w)$ new parts, since $u\le w$ and $p_t$ has nonnegative coefficients.
        After $s$ steps along a branch, the clique number is at most $\rho^s w$.
        Hence every branch ends in a stable set after at most $h=\lceil\log_{1/\rho}w\rceil$ steps.
        $V(G)$ therefore gives rise to at most $p_t(w)^h$ stable sets.
        Hence $\chi(G)\le q\,p_t(w)^h$.

        We have $p_t(w)\le p_t(1)w^{\deg p_t}$ and $h\le (1+1/\log(1/\rho))\log w$ since $\log w\ge 1$.
        Thus $\chi(G)\le q\,w^{c_t\log w}$ with $c_t=(\deg p_t+\log p_t(1))(1+1/\log(1/\rho))$.
    \end{proof}

    In the rest of this paper, we prove Theorem \ref{thm:ordered}.

\section{Separating overlapping connected sets}\label{sec:trim}

    We begin the induction for Theorem~\ref{thm:ordered}.
    If $k=2$, no edge joins different label classes, so $\omega(G)\le w-d$.
    We may therefore take $b_2=1$ and $p_2(w)=1$.
    Fix $k\ge 3$ and assume the theorem for $k-1$.
    Throughout this section and Section~\ref{sec:forest}, fix $G,\ell,w,d$ as in Theorem~\ref{thm:ordered} for $k$ and put
    \[
        a=p_{k-1}(w),\qquad b=b_{k-1},\qquad r=\lceil d/2\rceil.
    \]
    The two inequalities $r\ge d/2$ and $r-1<d/2$ will be used to bound the clique numbers of different parts of the partition.

    For a positive integer $m$ and a real number $0<e<w$, an \emph{$(m,e)$-partition} of $X\subseteq V(G)$ is a partition of $X$ into at most $m$ sets of clique number at most $w-e$.
    We allow empty parts.
    A partition of a set restricts to a partition of any subset.
    Thus when several sets cover $X$, we may combine their partitions by removing repeated occurrences of vertices and adding the numbers of parts.
    Two disjoint sets are \emph{anticomplete} if no edge joins them.
    If pairwise disjoint, pairwise anticomplete sets each admit an $(m,e)$-partition, so does their union, by combining parts with the same index.

    The following observation allows us to combine partitions of label classes even when there are edges between the classes.

    \begin{observation}\label{obs:transfer}
        Let $Z\subseteq V(G)$ and let $\sigma$ be a labeling of $G[Z]$ satisfying $\Pk{k-1}$.
        If every class of $\sigma$ admits an $(m,e)$-partition, then $Z$ admits an $(am,e/b)$-partition.
    \end{observation}
    \begin{proof}
        Number the parts of each class from $1$ to $m$.
        For each $i$, let $Z_i$ be the union of the parts numbered $i$.
        The graph $G[Z_i]$ has clique number at most $w$, the restriction of $\sigma$ satisfies $\Pk{k-1}$, and each restricted class has clique number at most $w-e$.
        The induction hypothesis with parameters $w,e$ gives an $(a,e/b)$-partition of each $Z_i$.
        Combining these $m$ partitions proves the assertion.
    \end{proof}

    For $X\subseteq V(G)$ let $N(X)$ consist of the vertices outside $X$ with a neighbor in $X$.
    Write $N[X]=X\cup N(X)$, $N_U(X)=N(X)\cap U$, and $N(v)=N(\{v\})$.
    We identify a component with its vertex set and call a nonempty set $X$ connected if $G[X]$ is connected.
    An induced path \emph{from $x$ into $X$} has first vertex $x\notin X$ and all its other vertices in $X$.
    For $s\ge 2$ define
    \[
        B_s(X)=\{x\in N(X):\text{there is no induced }P_s\text{ from }x\text{ into }X\}.
    \]
    We always compute $B_s(X)$ in $G$, even when $X$ is obtained by decomposing a proper subset of $V(G)$.
    We have $B_2(X)=\emptyset$ and $B_s(X)\subseteq B_{s+1}(X)$, since the first $s$ vertices of an induced $P_{s+1}$ induce a $P_s$.
    Also, if $D\subseteq X$, then $B_s(X)\cap N(D)\subseteq B_s(D)$, since every path into $D$ from outside $X$ is also a path into $X$.

    For nonempty $X$ put $\mu(X)=\min_{x\in X}\ell(x)$ and $I(X)=\{x\in X:\ell(x)=\mu(X)\}$.
    We will use the following estimate both for intersecting sets and for sets nested along a branch of a tree.

    \begin{observation}\label{obs:minima}
        Let $\mathcal F$ be a family of nonempty subsets of $U\subseteq V(G)$.
        If $\omega(B_k(X)\cap U)<r$ for each $X\in\mathcal F$, then $\omega(\bigcup_{X\in\mathcal F} I(X))\le w-d+r-1<w-d/2$.
    \end{observation}
    \begin{proof}
        Let $Q$ be a nonempty clique in the union and choose $y\in Q$ with largest label.
        Choose $X\in\mathcal F$ with $y\in I(X)$.
        At most $w-d$ vertices of $Q$ have label $\ell(y)$.
        Every other vertex $x$ of $Q$ is adjacent to $y$ and has label strictly smaller than every label in $X$.
        In particular $x\notin X$, and an induced $P_k$ from $x$ into $X$ would contradict $\Pk{k}$.
        All such vertices therefore belong to $B_k(X)\cap U$, so there are at most $r-1$ of them.
        Thus $|Q|\le w-d+r-1<w-d/2$.
    \end{proof}

    The next lemma replaces a family of connected sets by disjoint, pairwise anticomplete connected sets.
    Cutting down a set can create new neighbors, so we must check that the restriction on paths entering the set survives this operation.

    \begin{lemma}\label{lem:trim}
        Let $U\subseteq V(G)$, let $2\le s\le k-1$, and let $\mathcal X$ be a family of nonempty connected subsets of $U$.
        Suppose that $N_U(X)\subseteq B_s(X)$ and $\omega(N_U(X))<r$ for each $X\in\mathcal X$.
        Then there is a family $\mathcal D$ of pairwise disjoint, pairwise anticomplete nonempty connected sets with the following properties.
        Each $D\in\mathcal D$ is contained in a member of $\mathcal X$ and satisfies $N_U(D)\subseteq B_s(D)$.
        The set $(\bigcup\mathcal X)\setminus\bigcup\mathcal D$ admits an $(a+1,d/(2b))$-partition.
    \end{lemma}
    \begin{proof}
        List the distinct inclusion-maximal members of $\mathcal X$ as $X_1,\ldots,X_n$ in nondecreasing order of $\mu_i=\mu(X_i)$, breaking ties arbitrarily.
        Their union is $\bigcup\mathcal X$.
        Assign each vertex $y$ of this union to the least index $i$ such that $y\in N[X_i]$.
        The vertices assigned to $i$ that lie in $X_i$ form the set $C_i=X_i\setminus\bigcup_{h<i}N[X_h]$.
        Let $E_i$ consist of the other vertices assigned to $i$, so $E_i\subseteq N_U(X_i)$.
        The assignment uses the original sets $X_i$, even when $C_i$ is empty.

        Let $\mathcal D$ consist of the components of all the graphs $G[C_i]$.
        They are pairwise disjoint and anticomplete because $C_i$ is disjoint from $N[X_h]$ whenever $h<i$.
        Fix a component $D$ of $G[C_i]$ and a vertex $z\in N_U(D)$.
        If $z\notin X_i$, then $z\in N_U(X_i)\subseteq B_s(X_i)$ and hence $z\in B_s(D)$.
        Suppose that $z\in X_i$.
        Since $z$ has a neighbor in $D$ but does not belong to $D$, it cannot lie in $C_i$.
        Thus $z\in N[X_h]$ for some $h<i$.
        As $D$ is anticomplete to $X_h$, we have $z\notin X_h$.

        By maximality, $X_h\setminus X_i$ is nonempty.
        Since $X_h$ is connected and $z$ has a neighbor in $X_h$, there is a shortest path in $G[X_h\cup\{z\}]$ from $X_h\setminus X_i$ to $z$.
        Let $x$ be its first vertex.
        The path is induced, and all vertices after $x$ lie in $X_i$ by minimality of its length.
        Thus $x\in N_U(X_i)\subseteq B_s(X_i)$.
        All vertices before $z$ lie in $X_h$ and have no neighbors in $D$.
        If there were an induced $P_s$ from $z$ into $D$, appending it at $z$ would give an induced path with at least $s+1$ vertices, all but $x$ in $X_i$.
        Its first $s$ vertices contradict $x\in B_s(X_i)$.
        This proves $N_U(D)\subseteq B_s(D)$.

        It remains to partition $E=\bigcup_i E_i$.
        For $y\in E_i$ choose an inclusion-maximal member $X_h$ containing $y$.
        The assignment gives $h>i$ and hence $\ell(y)\ge\mu_h\ge\mu_i$.
        If $\ell(y)=\mu_i$, then $y\in I(X_h)$.
        Since $B_k(X_h)\cap U\subseteq N_U(X_h)$, Observation~\ref{obs:minima} shows that all the vertices for which equality holds form one set of clique number less than $w-d/2$.

        Put $E_i^+=\{y\in E_i:\ell(y)>\mu_i\}$ and give each vertex of $E_i^+$ the new label $i$.
        Suppose that $y_1$-$\cdots$-$y_{k-1}$ is an induced path in $\bigcup_i E_i^+$ with $y_j\in E_{i_j}^+$ and $i_1<i_j$ for every $j\ge 2$.
        Put $i=i_1$.
        For $j\ge 2$, the assignment gives $y_j\notin N[X_i]$, and $\ell(y_j)>\mu_{i_j}\ge\mu_i$.
        Also $\ell(y_1)>\mu_i$.
        Take a shortest path in $G[X_i\cup\{y_1\}]$ from $I(X_i)$ to $y_1$.
        Such a path exists since $X_i$ is connected and $y_1\in N(X_i)$.
        It has at least one edge and no internal vertex in $I(X_i)$.
        Appending $y_2,\ldots,y_{k-1}$ gives an induced path on at least $k$ vertices, since these vertices have no neighbors in $X_i$.
        Its first vertex has original label $\mu_i$ and all other vertices have strictly larger original labels.
        Its first $k$ vertices contradict $\Pk{k}$.

        The new labeling therefore satisfies $\Pk{k-1}$.
        Each class $E_i^+$ has clique number at most $r-1<d/2\le w-d/2$.
        The induction hypothesis with parameters $w,d/2$ gives an $(a,d/(2b))$-partition of $\bigcup_i E_i^+$.
        Since $b\ge 1$, the vertices in the equality case form at most one further part.
    \end{proof}

\section{The recursive decomposition}\label{sec:forest}

    We will apply Lemma~\ref{lem:trim} repeatedly inside connected sets.
    The resulting sets form a rooted forest.
    We first show how to combine the partitions of the vertices removed at different depths.

    Each node of the forest is a nonempty connected set of vertices of $G$.
    The roots are pairwise disjoint and pairwise anticomplete.
    The children of a node $U$ are pairwise disjoint, pairwise anticomplete proper subsets of $U$.
    In particular, any two nodes that are incomparable in the ancestor order are disjoint and anticomplete.
    A vertex is \emph{left at $U$} if it belongs to $U$ and to none of its children.
    Each vertex in the union of the roots is left at exactly one node, since it belongs to at most one child at each step and the sets strictly decrease along a branch.

    \begin{lemma}\label{lem:depth}
        In such a forest, let $E_U$ be a subset of the vertices left at each node $U$.
        Suppose that every $E_U$ admits an $(m,e)$-partition and that $E_U\cap N(D)\subseteq B_{k-1}(D)$ for every child $D$ of $U$.
        Then $\bigcup_U E_U$ admits an $(am,e/b)$-partition.
    \end{lemma}
    \begin{proof}
        Give every vertex of $E_U$ the label equal to the depth of $U$, with roots at depth zero.
        Distinct nodes of the same depth are incomparable, so each class of this labeling admits an $(m,e)$-partition.

        Suppose there is an induced path $x_1$-$\cdots$-$x_{k-1}$ in the union with $x_1\in E_U$ and all the other vertices at greater depth.
        The node at which $x_2$ is left is a descendant of $U$, since $x_1$ and $x_2$ are adjacent.
        Let $D$ be the child of $U$ containing $x_2$.
        Any node deeper than $U$ outside the subtree rooted at $D$ is incomparable with $D$ and hence anticomplete to $D$.
        Since the subpath on $x_2,\ldots,x_{k-1}$ is connected, all its vertices belong to $D$.
        This gives an induced $P_{k-1}$ from $x_1$ into $D$, contrary to $x_1\in E_U\cap N(D)\subseteq B_{k-1}(D)$.
        The depth labeling satisfies $\Pk{k-1}$, so Observation~\ref{obs:transfer} gives the required partition.
    \end{proof}

    We now introduce a second induction, on the number $j$ of vertices in a path entering a connected set.
    We keep $G,\ell,k,w,d,a,b,r$ fixed during this induction.
    For $j<k$ we retain connected sets $A$ for which $B_j(A)$ contains no clique of size $r$.
    If instead we find such a clique $K$ at a node $U$, the common neighborhood of $K$ in $U$ has clique number at most $w-r$.
    The rest of $U$ is covered by the sets $U\setminus N(v)$ for $v\in K$.
    We apply the induction hypothesis for $j-1$ to each $U\setminus N(v)$.
    For a resulting set $X\subseteq U\setminus N(v)$, an induced $P_{j-1}$ from a neighbor of $v$ in $U$ into $X$ could be extended by prepending $v$.
    This is how we control the neighbors of $X$ that were absent from the recursive call.
    At $j=k$, Observation~\ref{obs:minima} allows us to deal with the sets that would otherwise be retained.

    Put $L=4wa^2$ and $e_j=d/(2b^{j-1})$ for $2\le j\le k$.
    Thus $e_2=d/(2b)$ and $e_j=e_{j-1}/b$ for $j\ge 3$.

    \begin{lemma}\label{lem:decompose}
        Let $V\subseteq V(G)$ and $2\le j\le k$.
        If $j<k$, there is a family $\mathcal A$ of pairwise disjoint, pairwise anticomplete nonempty connected subsets of $V$ such that
        \begin{enumerate}
            \item $\omega(B_j(A))<r$ for every $A\in\mathcal A$,
            \item $N_V(A)\subseteq B_{j-1}(A)$ for every $A\in\mathcal A$ if $j\ge 3$, and $N_V(A)=\emptyset$ if $j=2$,
            \item $V\setminus\bigcup\mathcal A$ admits an $(L^{j-2},e_j)$-partition.
        \end{enumerate}
        If $j=k$, the whole set $V$ admits a $(1+L^{k-2},e_k)$-partition.
    \end{lemma}
    \begin{proof}
        We induct on $j$, proving the assertion for all subsets $V$ of the fixed graph $G$.
        When $j=2$, take all components of $G[V]$ as the members of $\mathcal A$.
        Since $B_2(A)=\emptyset$ and the remainder is empty, all three conditions hold.

        Fix $3\le j\le k$ and assume the assertion for $j-1$.
        Construct a forest whose roots are the components of $G[V]$.
        At each node $U$ we specify its children and a subset $E_U$ of the vertices left at $U$.
        We will obtain an $(M_j,e_{j-1})$-partition of each $E_U$, where $M_j=rL^{j-3}+a+2$.
        The rule depends on whether $B_j(U)$ contains a clique of size $r$.

        \emph{Case 1.} Suppose that $\omega(B_j(U))<r$.
        Set $E_U=\emptyset$.
        If $j<k$, retain $U$ as a member of $\mathcal A$ and give it no children.
        If $j=k$, set aside $I(U)$ and take the components of $G[U\setminus I(U)]$ as the children of $U$.
        These children are proper subsets of $U$ since $I(U)$ is nonempty.

        \emph{Case 2.} Suppose that $\omega(B_j(U))\ge r$.
        Choose a clique $K\subseteq B_j(U)$ of size $r$.
        For each $v\in K$ apply the induction hypothesis for $j-1$ to $U_v=U\setminus N(v)$.
        Let $\mathcal X_v$ be the resulting family and put $R_v=U_v\setminus\bigcup\mathcal X_v$.
        Thus $R_v$ admits an $(L^{j-3},e_{j-1})$-partition.

        Fix $X\in\mathcal X_v$.
        We claim that $N_U(X)\subseteq B_{j-1}(X)$.
        If $j=3$, then $N_{U_v}(X)=\emptyset$ by the base case.
        If $j\ge 4$, then $N_{U_v}(X)\subseteq B_{j-2}(X)\subseteq B_{j-1}(X)$ by induction.
        Now take $x\in N_U(X)\setminus U_v$.
        We have $vx\in E(G)$ and $v$ has no neighbors in $X$.
        Prepending $v$ to an induced $P_{j-1}$ from $x$ into $X$ would therefore give an induced $P_j$ from $v$ into $U$, contrary to $v\in B_j(U)$.
        This proves the claim.
        The induction hypothesis bounds $\omega(B_{j-1}(X))$ in the whole graph $G$, so it gives $\omega(N_U(X))<r$ even for the enlarged neighborhood in $U$.


        Put $\mathcal X=\bigcup_{v\in K}\mathcal X_v$.
        Each vertex in $U\setminus\bigcup\mathcal X$ is either adjacent to all of $K$ or belongs to some $R_v$.
        Any clique in $U$ whose vertices are all adjacent to every vertex of $K$ forms a clique together with $K$, and thus has size at most $w-r\le w-d/2$.
        Since $e_{j-1}\le d/2$, the set $U\setminus\bigcup\mathcal X$ admits a $(1+rL^{j-3},e_{j-1})$-partition.

        Apply Lemma~\ref{lem:trim} to $\mathcal X$ with $s=j-1$ and take the resulting sets $D$ as the children of $U$.
        They are proper subsets of $U$ because each lies in some $U_v$ and every $v\in K$ has a neighbor in $U$.
        For every child $D$ we have $N_U(D)\subseteq B_{j-1}(D)$.
        Let $E_U$ consist of all the vertices left at $U$.
        Besides $U\setminus\bigcup\mathcal X$, it contains the part of $\bigcup\mathcal X$ left over in Lemma~\ref{lem:trim}, which admits an $(a+1,e_2)$-partition.
        Since $e_2\ge e_{j-1}$ and $(1+rL^{j-3})+(a+1)=M_j$, the set $E_U$ admits the required $(M_j,e_{j-1})$-partition.
        This also covers the possibility that $U$ has no children.

        \emph{Combining the partitions.}
        The forest is finite because the size of a node strictly decreases along every branch.
        In Case~1 we have $E_U=\emptyset$, so the condition of Lemma~\ref{lem:depth} on the neighbors of each child is vacuous, even when we set aside $I(U)$.
        In Case~2 it holds because $B_{j-1}(D)\subseteq B_{k-1}(D)$.
        Thus Lemma~\ref{lem:depth} gives an $(aM_j,e_j)$-partition of $E=\bigcup_U E_U$.
        Since $L\ge 1$, $r\le w$, $w\ge 2$ and $a\ge 1$, we have
        \[
            aM_j\le a(r+a+2)L^{j-3}\le 4wa^2 L^{j-3}=L^{j-2}.
        \]

        Suppose first that $j<k$.
        The retained nodes are leaves, so they are pairwise disjoint and anticomplete.
        Each satisfies the first condition by Case~1.
        For $A\in\mathcal A$, any $x\in N_V(A)$ must have been left at a proper ancestor $U$ of $A$, since all nodes incomparable with $A$ are anticomplete to it.
        Such a node $U$ has children and hence was treated in Case~2.
        If $D$ is its child containing $A$, then $x\in N_U(D)\subseteq B_{j-1}(D)$.
        Since $x$ has a neighbor in $A\subseteq D$, we obtain $x\in B_{j-1}(A)$.
        Finally $V\setminus\bigcup\mathcal A=E$, which proves the third condition.

        Suppose now that $j=k$.
        Let $\mathcal F$ consist of the nodes treated in Case~1.
        Each $U\in\mathcal F$ satisfies $\omega(B_k(U))<r$.
        Since $V\setminus E=\bigcup_{U\in\mathcal F}I(U)$, Observation~\ref{obs:minima} with ambient set $V$ gives $\omega(V\setminus E)<w-d/2$.
        As $e_k\le d/2$, one additional part suffices.
    \end{proof}

    \begin{proof}[Proof of Theorem~\ref{thm:ordered}]
        The case $k=2$ was settled at the start of Section~\ref{sec:trim}.
        For $k\ge 3$ define
        \[
            b_k=2b_{k-1}^{\,k-1},\qquad
            p_k(w)=1+\bigl(4w\,p_{k-1}(w)^2\bigr)^{k-2}.
        \]
        In particular $b_k\ge 1$ and $p_k$ is a nonzero polynomial with nonnegative integer coefficients.
        Applying Lemma~\ref{lem:decompose} with $j=k$ and $V=V(G)$ gives the desired partition, since $e_k=d/b_k$ and $1+L^{k-2}=p_k(w)$.
    \end{proof}

\section*{Use of generative AI} 

    The proof presented in this paper was developed through a series of discussions with ChatGPT-6.3 (OpenAI).
    The authors have verified all arguments and take full responsibility for the content of the paper.

\end{document}